\documentclass[10 pt]{amsart}
\usepackage{amsmath, amssymb, xy, color, tikz,url}
\usepackage{libertinus}
\xyoption{all}
\usepackage{hyperref}
\usepackage{geometry}
 \newtheorem{theorem}{Theorem}[section]
 \newtheorem{lemma}[theorem]{Lemma}
 \newtheorem{proposition}[theorem]{Proposition}
 \newtheorem{corollary}[theorem]{Corollary}
 \newtheorem{remark}{Remark}
 \newtheorem{definition}[theorem]{Definition}
 \newtheorem{example}[theorem]{Example}

\newcommand{\CC}{\mathbf C}
\newcommand{\ZZ}{\mathbf Z}
\newcommand{\Sym}{\mathrm{Sym}}

\DeclareMathOperator{\End}{\mathrm{End}}

\newcommand{\Inv}{\mathrm{Inv}}
\newcommand{\Jnk}{\tilde{J}(n,k)}
\newcommand{\sgn}{\mathrm{sgn}}

\DeclareMathOperator{\Aut}{\mathrm{Aut}}
\DeclareMathOperator{\Ad}{\mathrm{A}}

\newcommand{\supp}{\mathrm{supp}}
\newcommand{\GL}{\mathrm{GL}}

\begin{document}
	
\title[Alternating Tensor Spaces and Twisted Johnson Graphs]
{Centralizer Algebras for Alternating Tensor Spaces and Twisted Johnson Graphs}
\author[Digjoy Paul]{Digjoy Paul}
\address{Department of Mathematics,
	SRM University-AP,
	Amaravati 522240,
	Andhra Pradesh,
	India}
\email{digjoypaul@gmail.com}
\pagestyle{headings}

\begin{abstract}
	
	We develop a general method for constructing orbit bases of centralizer algebras associated with permutation representations twisted by a $1$-cocycle $\epsilon$. When applied to tensor products of exterior powers $\wedge^{\lambda_1}(\CC^n)\otimes\cdots\otimes\wedge^{\lambda_r}(\CC^n)$, realized as twisted permutation representations of the symmetric group $S_n$, this method yields a basis of the corresponding centralizer algebra indexed by $\epsilon$-compatible orbits, which are characterized combinatorially by restricted multiset partitions.
	
	For positive integers $n$ and $k$ with $1\leq k<n$, we introduce the twisted Johnson graph $\Jnk$, a signed analogue of the classical Johnson graph. We show that its signed adjacency operator $\Ad$ generates the centralizer algebra $\End_{S_n}(\wedge^k(\CC^n))$ and satisfies the quadratic relation
	\[
	\Ad^2=k(n-k)I+(n-2k)\Ad.
	\]
	
	We determine the spectrum of $\Jnk$, showing that it has two distinct eigenvalues, $n-k$ and $-k$, with respective multiplicities $\binom{n-1}{k-1}$ and $\binom{n-1}{k}$. We also construct explicit eigenvectors for the corresponding eigenspaces.
	
	Finally, we determine the automorphism groups of the twisted
	Johnson graphs. For $2\leq k\leq n-2$, these groups are
	isomorphic to the cyclic group of order two when $k$ is
	even, and to the dihedral group of order $2n$ when $k$
	is odd. The boundary cases $k=1$ and $k=n-1$ are also
	treated.

\end{abstract}



\maketitle
\section{Introduction}
Centralizer algebras arise naturally in representation theory, with
connections to invariant theory, mathematical physics, and algebraic
combinatorics. Let $G$ be a group and let $V$ be a finite-dimensional
$G$-representation. The centralizer algebra of $V$ is the algebra of
linear transformations that commute with the action of $G$
\[
\End_G(V)
=
\{T:V\to V\mid T(g\cdot v)=g\cdot T(v)
\text{ for all }g\in G,\ v\in V\}.
\]

The study of centralizer algebras connects seemingly different areas of
mathematics. The Schur algebra \cite{Schur1927} provides a framework
for studying polynomial representations of general linear group $\GL_n(\CC)$, while the
Temperley--Lieb algebra connects representation theory with knot theory
and played a central role in the discovery of the Jones polynomial. The partition algebra originally arose in the study of the potts model
in statistical mechanics through the independent work of Jones \cite{Jones}
and Martin \cite{Martin}. Jones realized the partition algebra
$\mathcal{P}_k(n)$ as the centralizer algebra of the diagonal action of
$S_n$ on the tensor space $(\CC^n)^{\otimes k}$. The orbit structure of
the $S_n$-action gives rise to the \emph{orbit basis}, indexed by
\emph{set partitions}, while a diagrammatic basis provides explicit
combinatorial multiplication. The partition algebra has since found
applications in a range of problems in representation theory and
algebraic combinatorics, including questions involving Kronecker
coefficients, restriction problems etc, see \cite{BH} and the references therein.

The same perspective extends beyond tensor powers to other polynomial
functors. In joint work with Narayanan and Srivastava ~\cite{NPS}, we introduced \emph{the multiset partition
algebra}, based on multiset partitions, by considering
the action of $S_n$ on the symmetric tensors space $\Sym^k(\CC^n)$.
We studied its structural properties, including semisimplicity and
cellularity, and explored its combinatorial aspects through multiset
partition tableaux. Further developments in this direction include the spherical partition
algebra ~\cite{spherical}, which extends the study to non-semisimple setup. Another variant of the multiset partition algebra has also been studied by Orellana--Zabrocki~\cite{OZMPA}.

A common feature of these constructions is that for a permutation
representation $\CC [X]$ of a finite group $G$, the $G$-orbits of $X\times X$ index a natural
basis of the centralizer algebra $\End_G(\CC[X])$; see, for example, \cite{rtcv}. This idea naturally leads to the question:

\vspace{0.1cm}

\textit{can the orbit-theoretic description be
extended beyond permutation representations?}

\vspace{0.1cm}

This question arises naturally for exterior powers. The $k$-th exterior power
$\wedge^k(\CC^n)$ is an irreducible polynomial representation of
$\GL_n(\CC)$, and hence becomes a representation of $S_n$ by restriction. Note that $\wedge^k(\CC^n)$ is
not a permutation representation of $S_n$ as the action on the
natural wedge basis involves signs arising from the alternating
structure. More generally, for a vector
$\lambda=(\lambda_1,\ldots,\lambda_r)$ of non-negative integers with $\lambda_{i} \leq n$, the tensor product of exterior powers
\[
\wedge^\lambda(\CC^n)
=
\wedge^{\lambda_1}(\CC^n)\otimes\cdots\otimes
\wedge^{\lambda_r}(\CC^n)
\]
is not a permutation representation of $S_n$.

In Section~\ref{sec:2}, we develop a framework, which we call \emph{twisted permutation representations}, to extend the orbit-theoretic approach for centralizer algebra beyond ordinary permutation representations for any finite group. The twisting is encoded by a $1$-cocycle $\epsilon$, and the orbits compatible with this cocycle give rise to a basis of the centralizer algebra; see Theorem~\ref{thm:basis}. This framework also yields formulas for the corresponding structure constants.

In Section~\ref{sec:3}, we first realize $\wedge^\lambda(\CC^n)$ as a
twisted permutation representation of $S_n$ by indexing its natural
basis by $0/1$ matrices with row sums $\lambda$ and letting $S_n$ act by
permuting columns. We give an explicit twist $\epsilon$ arising from the signs of
the wedge factors and prove that it satisfies the $1$-cocycle condition,
so that the resulting twisted permutation representation is precisely
$\wedge^\lambda(\CC^n)$. Applying the general framework, together with
a further combinatorial analysis of the $\epsilon$-compatible orbits, we
obtain a basis of
\[
\End_{S_n}\bigl(\wedge^\lambda(\CC^n)\bigr)
\]
indexed by \emph{restricted multiset partitions}; see
Theorem~\ref{thm:base}. A related basis construction appears in the mixed multiset partition
algebra, introduced in~\cite{wilson} as the centralizer algebra of the
$S_n$-action on
\[
\Sym^\alpha(\CC^n)\otimes\wedge^\beta(\CC^n).
\]
There, the basis is obtained from the diagram basis of the partition
algebra via an idempotent construction. In contrast, we obtain a
basis directly from the
$\epsilon$-compatible $S_n$-orbits; see Theorem~\ref{cor:orbit base}.

The general theory expresses the structure constants as weighted sums;
see Theorem~\ref{thm:structure constant}. However, it does not yield a simple multiplication rule, even for the two-dimensional algebra
$\End_{S_n}(\wedge^k(\CC^n))$. We address this case explicitly in Section~\ref{sec:4} by introducing
the twisted Johnson graph.

The Johnson graphs $J(n,k)$, an important class of distance-regular graphs, plays a central role in algebraic graph
theory, combinatorics, coding theory, and representation theory; see Brouwer, Cohen, and Neumaier~\cite{MR1002568} for a comprehensive study.  Its adjacency algebra
is the Bose--Mesner algebra of the Johnson association scheme, which is
the centralizer algebra
\[
\End_{S_n}(\CC \binom{[n]}{k})
\]
of the natural action of $S_n$ on $\binom{[n]}{k}$, the set of
$k$-subsets of $[n]=\{1,\ldots,n\}$. Filmus~\cite{Filmus_2016} uses the term \emph{slice of the Boolean
	hypercube} for the set $\binom{[n]}{k}$, viewed as the set of binary
vectors with exactly $k$ coordinates equal to $1$. This perspective motivates a twisted analogue of the Johnson graph,
 arising from the signed permutation action of $S_n$ on $\CC \binom{[n]}{k}$.
 
In Section~\ref{sec:4}, we introduce the twisted Johnson graph
$\tilde{J}(n,k)$ for positive integers $n$ and $k$ with $1 \leq k <n$. Its vertex set and adjacency relation are given by
\[
V\bigl(\tilde{J}(n,k)\bigr)=\binom{[n]}{k},
\qquad
S\sim T \iff |S\cap T|=k-1.
\]
The edges carry signs. For adjacent vertices
$S= (S \cap T) \cup\{a\}$ and $T= (S\cap T)\cup\{b\}$, we define the sign as
\[
\epsilon(S,T)
=
(-1)^{\big|\{u\in S\cap T \mid \min(a,b)<u<\max(a,b)\}\big |}.
\]

In Theorem~\ref{thm:signed adj}, we show that the signed
adjacency operator of $\widetilde J(n,k)$ is precisely the
nontrivial orbit-basis element $T_O$ of
$\End_{S_n}(\wedge^k(\CC^n))$. This identification gives
the following simple multiplication rule (see
Theorem~\ref{thm:structure-constants wedge}):
\[
T_O^2=k(n-k)I+(n-2k)T_O.
\]

The classical Johnson graph also provides a representation-theoretic
perspective on its spectrum. Its adjacency operator commutes with the
$S_n$-action on $\CC\binom{[n]}{k}$, whose decomposition into $S_n$-
irreducible representations accounts for its distinct eigenvalues and
their multiplicities, see \cite{KrebsShaheen}.

The corresponding decomposition of $\wedge^k(\CC^n)$ is also
well known (see~\cite[Theorem 3]{MR4245137} for a more general
result on alternating tensor spaces):
\[
\wedge^k(\CC^n)
\cong V_{(n-k+1,1^{k-1})}
\oplus V_{(n-k,1^k)},
\]
where $V_\lambda$ denotes the irreducible representation of $S_n$
corresponding to the partition $\lambda$ of $n$.
Thus one expects two eigenspaces for the signed adjacency operator of
$\tilde{J}(n,k)$, with multiplicities
\[
\binom{n-1}{k-1}
\qquad\text{and}\qquad
\binom{n-1}{k},
\]
given by the dimensions of these two irreducible representations. In
Theorem~\ref{thm:spec1} and Theorem~\ref{thm:spec2}, we construct
explicit eigenvectors realizing these two eigenspaces, with eigenvalues
$n-k$ and $-k$, respectively.

The study of graph automorphisms provides a natural way to
understand the symmetries of a graph. In the signed setting (see~\cite[Section~2]{MR2899889}),
the automorphism group further reveals how the signed-edges
restricts the symmetries of the underlying graph. 

Recall that, for $n\neq 2k$, the automorphism group of the
ordinary Johnson graph $J(n,k)$ is $S_n$, acting naturally
on $\binom{[n]}{k}$. Moreover, when $n=2k$, the complementation map
$A\mapsto A^c$ induces a graph isomorphism
$J(n,k)\cong J(n,n-k)$, and  it gives an
additional automorphism.
However, this map does not, in general, preserve the edge
signs in the twisted Johnson graphs. This motivates us to
determine which permutations in $S_n$ preserve the edge
signs and hence induce automorphisms of $\tilde J(n,k)$.

 In Section~\ref{sec:automorphism}, we show that, for $2\leq k\leq n-2$, the automorphism group
of $\tilde J(n,k)$ is isomorphic to $\ZZ_2$ when
$k$ is even, and to the dihedral group $D_n$ when $k$ is
odd. We also determine the automorphism groups in the
boundary cases $k=1$ and $k=n-1$. The key idea is to realize
these groups as automorphism groups of familiar graphs:
the cycle graph $C_n$ in the interior cases and the complete
bipartite graph $K_{\lceil n/2\rceil,\lfloor n/2\rfloor}$
when $k=n-1$; see Theorems~\ref{thm:even},
\ref{thm:odd}, and~\ref{thm:boundary}.

\section{Centralizer Algebras for Twisted Permutation Representations}
\label{sec:2}

\subsection{Twisted Permutation Representations}

Let  $G$ be a finite group acting on a finite set $X$, and let $\CC [X]$ denote the set of all $\CC$-valued functions on $X$.  Suppose that there is a map
$\epsilon: G \times X \rightarrow \CC^*$ satisfying the $1$-\emph{cocycle} conditions:
\begin{equation}
	\label{epsilon condition}
	 \epsilon(e,x)=1 \quad \text{and} \quad \epsilon(gh,x) = \epsilon(g,x )\epsilon(h,g^{-1}\cdot x),
\end{equation}
 for all $g,h \in G$ and $x\in X$.
 
 
Define $\rho_{\epsilon}: G \longrightarrow  GL(\CC[X])$ by
\begin{equation}
	\label{eq:twist rep}
\rho_{\epsilon}(g)f(x):=\epsilon(g,x)f(g^{-1}\cdot x), \quad \forall f \in \CC [X], g \in G, x \in X .
\end{equation}

The cocycle conditions in~\eqref{epsilon condition} ensure that
$(\rho_\epsilon,\CC[X])$ defines a representation of $G$.
We call $(\rho_\epsilon,\CC[X])$ the
$\epsilon$-twisted permutation representation of $G$ and denote it
by $\CC[X]_\epsilon$. Note that when $\epsilon=1$, this
representation reduces to the usual permutation representation of $G$.

The vector space $\CC[X]$ has a basis consisting of the
\emph{indicator functions} $\{\delta_x\mid x\in X\}$. Then \eqref{eq:twist rep} is equivalent to the action of $G$ on $\CC [X]$ given by
\begin{equation}
	\label{eq:twist action}
	g\cdot\delta_x:=\epsilon(g^{-1},x)\delta_{g\cdot x}.
\end{equation}

\subsection{Orbit Bases}

Given the representation $(\rho_{\epsilon},\CC [X])$, consider the associated centralizer algebra
\[
\End_{G}(\CC [X]_{\epsilon})
:=
\{T:\CC [X]\rightarrow\CC [X]\mid
T\circ\rho_{\epsilon}(g)=\rho_{\epsilon}(g)\circ T,
\quad\forall\,g\in G\}.
\]
Such operators $T$ are called \emph{intertwiners}. In \cite[Sections 2.4 and 4.2]{rtcv}, the author describes intertwiners for permutation representations twisted by a multiplicative character. We carry out a similar analysis for the twisted permutation representations.

Given a map $\phi:X\times X\rightarrow\CC$, consider the \emph{integral operator}
$T_{\phi}:\CC [X]\rightarrow\CC[X]$ defined by
\[
T_{\phi}f(x)
=
\sum_{y\in X}\phi(x,y)f(y),
\qquad
x\in X,\ f\in\CC [X].
\]

Denote the algebra of all $\CC$-linear operators on $\CC[X]$ by
$\End_{\CC}(\CC[X])$. Then the map
\[
\phi\longmapsto T_{\phi}
\]
gives an algebra isomorphism
\[
\CC[X\times X]\cong\End_{\CC}(\CC[X]),
\]
where the multiplication on $\CC[X\times X]$ is the convolution product
\begin{equation}
	\phi_1*\phi_2(x,z)
	=
	\sum_{y\in X}\phi_1(x,y)\phi_2(y,z).
\end{equation}

\begin{definition}
	We say that $\phi$ \emph{supports an intertwiner} if
	$T_{\phi}\in\End_{G}(\CC[X]_{\epsilon})$.
\end{definition}

\begin{proposition}
	\label{inter}
	The map $\phi$ supports an intertwiner if and only if
	\[
	\phi(w\cdot a,w\cdot b)
	=
	\phi(a,b)\epsilon(w^{-1},a)\epsilon(w^{-1},b)
	\]
	for all $a,b\in X$ and $w\in G$.
\end{proposition}

\begin{proof}
	For $f\in\CC[X]$ and $a\in X$, we have
	\begin{align*}
		\bigl(\rho_{\epsilon}(w^{-1})\circ T_{\phi}\circ\rho_{\epsilon}(w)\bigr)f(a)
		&=
		\epsilon(w^{-1},a)T_{\phi}\bigl(\rho_{\epsilon}(w)f\bigr)(w\cdot a)\\
		&=
		\epsilon(w^{-1},a)
		\sum_{b\in X}\phi(w\cdot a,b)\rho_{\epsilon}(w)f(b)\\
		&=
		\epsilon(w^{-1},a)
		\sum_{b\in X}\phi(w\cdot a,b)\epsilon(w,b)f(w^{-1}\cdot b)\\
		&=
		\epsilon(w^{-1},a)
		\sum_{b\in X}\phi(w\cdot a,w\cdot b)
		\epsilon(w,w\cdot b)f(b)\\
		&=
		\sum_{b\in X}\phi(w\cdot a,w\cdot b)
		\epsilon(w^{-1},a)\epsilon(w^{-1},b)f(b).
	\end{align*}
	Here, in the last equality, we use
	\[
	\epsilon(w,w\cdot b)=\epsilon(w^{-1},b),
	\]
	which follows from \eqref{epsilon condition}.
	
	Now, $\phi$ supports an intertwiner if and only if
	\[
	\rho_{\epsilon}(w^{-1})\circ T_{\phi}\circ\rho_{\epsilon}(w)
	=
	T_{\phi}
	\]
	for all $w\in G$. Hence, comparing the above expression with
	\[
	T_{\phi}f(a)=\sum_{b\in X}\phi(a,b)f(b),
	\]
	we obtain
	\[
	\phi(w\cdot a,w\cdot b)
	=
	\phi(a,b)\epsilon(w^{-1},a)\epsilon(w^{-1},b)
	\]
	for all $a,b\in X$ and $w\in G$, as required.
\end{proof}
	
\begin{definition}
	A pair $(a,b) \in X \times X $ is called \emph{$\epsilon$-compatible} if it satisfy the following condition
	\[
	\text{if } w\cdot a=a  \text{ and } w\cdot b=b \text{ hold for some } w\in G, \text{ then } \epsilon(w^{-1},a)\epsilon(w^{-1},b)=1.
	\]

\end{definition}
Let $X^2_{\epsilon}$ be the set of all $\epsilon$-compatible pairs in $X \times X$.

\begin{lemma}
	\label{lem:unionorbit}
	Under the diagonal action of $G$ on $X\times X$, if $(a,b)\in X^2_{\epsilon}$, then
	\[
	(g\cdot a,g\cdot b)\in X^2_{\epsilon}
	\]
	for all $g\in G$. In particular, $X^2_{\epsilon}$ is a union of $G$-orbits.
\end{lemma}
\begin{proof}
	Suppose that
	\[
	w\cdot(g\cdot a)=g\cdot a
	\quad\text{and}\quad
	w\cdot(g\cdot b)=g\cdot b
	\]
	for some $w\in G$. Then
	\[
	g^{-1}wg\cdot a=a
	\quad\text{and}\quad
	g^{-1}wg\cdot b=b.
	\]
	Since $(a,b)\in X^2_{\epsilon}$, we have
	\begin{equation}
		\label{Stable}
		\epsilon(g^{-1}w^{-1}g,a)\epsilon(g^{-1}w^{-1}g,b)=1.
	\end{equation}
	By the cocycle condition,
	\begin{align*}
		\epsilon(g^{-1}w^{-1}g,a)
		&=\epsilon(g^{-1}w^{-1},a)\epsilon(g,wg\cdot a)\\
		&=\epsilon(g^{-1}w^{-1},a)\epsilon(g,g\cdot a)\\
		&=\epsilon(g^{-1}w^{-1},a)\epsilon(g^{-1},a)\\
		&=\epsilon(w^{-1},g\cdot a).
	\end{align*}
	Similarly,
	\[
	\epsilon(g^{-1}w^{-1}g,b)
	=
	\epsilon(w^{-1},g\cdot b).
	\]
	Thus \eqref{Stable} reduces to
	\[
	\epsilon(w^{-1},g\cdot a)\epsilon(w^{-1},g\cdot b)=1.
	\]
	Hence $(g\cdot a,g\cdot b)\in X^2_{\epsilon}$, as required.
\end{proof}

\begin{definition}
	Let $G\backslash X^2_{\epsilon}$ denote the set of $G$-orbits in $X^2_{\epsilon}$. For each orbit $O\in G\backslash X^2_{\epsilon}$, fix a base point $(x_O,y_O)\in O$. Define
	\[
	\phi_O(x,y):=
	\begin{cases}
		\epsilon(g^{-1},x_O)\epsilon(g^{-1},y_O),
		& \text{if }(x,y)=(g\cdot x_O,g\cdot y_O)\text{ for some }g\in G,\\
		0,
		& \text{otherwise}.
	\end{cases}
	\]
\end{definition}

Observe that $\phi_O(x_O,y_O)=1$. Indeed, if
\[
(x_O,y_O)=(g\cdot x_O,g\cdot y_O)
\]
for some $g\in G$, then $(x_O,y_O)$ is $\epsilon$-compatible. Hence
\[
\epsilon(g^{-1},x_O)\epsilon(g^{-1},y_O)=1.
\]
 
\begin{lemma}
	\label{lem:suppinter}
	The map $\phi_O$ is well-defined and supports an intertwiner.
\end{lemma}

\begin{proof}
	Suppose that there exist $g,h\in G$ such that
	\[
	(g\cdot x_O,g\cdot y_O)=(h\cdot x_O,h\cdot y_O).
	\]
	Then
	\[
	g^{-1}h\cdot x_O=x_O
	\quad\text{and}\quad
	g^{-1}h\cdot y_O=y_O.
	\]
	Since $(x_O,y_O)\in X^2_{\epsilon}$, we have
	\begin{equation}
		\label{eq:th}
		\epsilon(h^{-1}g,x_O)\epsilon(h^{-1}g,y_O)=1.
	\end{equation}
	Now, by the cocycle condition,
	\begin{align*}
		\epsilon(h^{-1}g,x_O)
		&=\epsilon(h^{-1},x_O)\epsilon(g,h\cdot x_O)\\
		&=\epsilon(h^{-1},x_O)\epsilon(g,g\cdot x_O)\\
		&=\epsilon(h^{-1},x_O)\epsilon(g^{-1},x_O).
	\end{align*}
	Similarly,
	\[
	\epsilon(h^{-1}g,y_O)
	=
	\epsilon(h^{-1},y_O)\epsilon(g^{-1},y_O).
	\]
	Therefore, \eqref{eq:th} reduces to
	\begin{equation}
		\label{eq:inter}
		\epsilon(h^{-1},x_O)\epsilon(g^{-1},x_O)
		\epsilon(h^{-1},y_O)\epsilon(g^{-1},y_O)=1.
	\end{equation}
	Hence,
	\[
	\epsilon(g^{-1},x_O)\epsilon(g^{-1},y_O)
	=
	\epsilon(h^{-1},x_O)\epsilon(h^{-1},y_O),
	\]
	which shows that $\phi_O$ is well-defined.
	
	For the second assertion, by Proposition~\ref{inter}, it suffices to show that
	\[
	\phi_O(w\cdot a,w\cdot b)
	=
	\phi_O(a,b)\epsilon(w^{-1},a)\epsilon(w^{-1},b)
	\]
	for all $a,b\in X$ and $w\in G$.
	
	If $(a,b)\notin O$, then $(w\cdot a,w\cdot b)\notin O$, since $O$ is a $G$-orbit. Hence both sides are zero. Suppose now that $(a,b)\in O$. Then there exists $g\in G$ such that
	\[
	(a,b)=(g\cdot x_O,g\cdot y_O).
	\]
	Consequently,
	\[
	(w\cdot a,w\cdot b)
	=
	(wg\cdot x_O,wg\cdot y_O),
	\]
	and hence
	\[
	\phi_O(w\cdot a,w\cdot b)
	=
	\epsilon(g^{-1}w^{-1},x_O)
	\epsilon(g^{-1}w^{-1},y_O).
	\]
	
	On the other hand,
	\begin{align*}
		&\phi_O(a,b)\epsilon(w^{-1},a)\epsilon(w^{-1},b)\\
		&\quad=
		\epsilon(g^{-1},x_O)\epsilon(g^{-1},y_O)
		\epsilon(w^{-1},w^{-1}g\cdot x_O)
		\epsilon(w^{-1},w^{-1}g\cdot y_O).
	\end{align*}
	By the cocycle condition,
	\[
	\epsilon(w^{-1},w^{-1}g\cdot x_O)
	\epsilon(g^{-1}w,x_O)
	=
	\epsilon(g^{-1},x_O),
	\]
	and similarly,
	\[
	\epsilon(w^{-1},w^{-1}g\cdot y_O)
	\epsilon(g^{-1}w,y_O)
	=
	\epsilon(g^{-1},y_O).
	\]
	Thus
	\[
	\phi_O(a,b)\epsilon(w^{-1},a)\epsilon(w^{-1},b)
	=
	\epsilon(g^{-1}w^{-1},x_O)
	\epsilon(g^{-1}w^{-1},y_O),
	\]
	which is $\phi_O(w\cdot a,w\cdot b)$. Hence $\phi_O$ supports an intertwiner.
\end{proof}
For $O\in G\backslash X^2_{\epsilon}$, let $T_O$ denote the operator
$T_{\phi_O}$ associated with the kernel $\phi_O$. The following theorem
follows from Lemma~\ref{lem:suppinter}.

\begin{theorem}
	\label{thm:basis}
	The set
	\[
	\{T_O\mid O\in G\backslash X^2_{\epsilon}\}
	\]
	forms a basis of $\End_G(\CC [X]_{\epsilon})$. Consequently,
	\[
	\dim_{\CC}\bigl(\End_G(\CC [X]_{\epsilon})\bigr)
	=
	\lvert G\backslash X^2_{\epsilon}\rvert.
	\]
\end{theorem}

When $\epsilon=1$, the basis in Theorem~\ref{thm:basis} is called the \emph{orbit basis} of the centralizer algebra; see \cite{BH}.

We have an explicit formula for the structure constants.
\begin{theorem}
	\label{thm:structure constant}
	For $O_1,O_2\in G\backslash X^2_{\epsilon}$, write
	\[
	T_{O_1}T_{O_2}
	=
	\sum_{O\in G\backslash X^2_{\epsilon}}
	C^O_{O_1O_2}T_O.
	\]
	Then
	\[
	C^O_{O_1O_2}
	=
	\sum_{\substack{y\in X\\
			(x_O,y)\in O_1,\ (y,z_O)\in O_2}}
	\phi_{O_1}(x_O,y)\phi_{O_2}(y,z_O),
	\]
	where $(x_O,z_O)$ is the fixed base point of $O$.
\end{theorem}

\section{Centralizer Algebras for Alternating Tensor Spaces}
\label{sec:3}

\subsection{Exterior Powers}

Let $\{e_1,\ldots, e_n\}$ be the standard basis of $\CC^n$.
The $k$-th exterior tensor power space $\wedge^k(\CC^n)$ has a natural basis
\[\{e_{i_1}\wedge e_{i_2}\wedge\cdots\wedge e_{i_k} \mid 1\le i_1 < i_2 < \cdots < i_k \le n\},\]
 where $e_j \wedge e_i= -e_i \wedge e_j$ for $i<j$.

 The defining action of $GL_n(\CC)$ on $\CC^n$ extends diagonally to $(\CC^n)^{\otimes k}$ and so it acts on $\wedge^k(\CC^n)$. We can restrict this action to the subgroup $S_n$ of permutation matrices seating inside $GL_n(\CC)$. Explicitly,

\begin{equation}
	\label{eq: wedge action}
w \cdot e_{i_1}\wedge e_{i_2}\wedge\cdots\wedge e_{i_k}=e_{w(i_1)}\wedge e_{w(i_2)}\wedge\cdots\wedge e_{w(i_k)} \, \text{ for } w \in S_n
\end{equation}
and then extend linearly to $\wedge^k(\CC^n)$.

Denote by
\[
E(n,k)=\left\{(a_1,\ldots,a_n)\in\{0,1\}^n
\;\middle|\; \sum_{i=1}^n a_i=k\right\}
\]
the set of binary vectors with exactly $k$ coordinates equal to $1$,
also known as the \emph{slice of the Boolean hypercube}
(terminology used by Filmus~\cite{Filmus_2016}).
Consider the $S_n$ action on $E(n,k)$ defined by
\begin{equation}
	\label{eq: action}
w\cdot(a_1,\ldots,a_n)=(a_{w^{-1}(1)},\ldots,a_{w^{-1}(n)}).
\end{equation} 

Given $a=(a_1,\ldots,a_n) \in E(n,k)$ and $w \in S_n$, denote  the set of inversion pairs of $w$ by
 \[
\Inv(w)=\{(i,j) \mid 1\leq  i<j \leq n, w(i)>w(j)\}
\]

and denote the support of $a$ by

\[
\supp(a)=\{(i,j) \mid 1\leq  i<j \leq n, a_i=a_j=1\}.
\]

 Define the map $\epsilon:S_n \times E(n,k) \rightarrow \{1,-1\}$ defined by

\begin{equation}
	\label{eq:sign}
	\epsilon (w,a)=(-1)^{|\Inv(w^{-1}) \cap \supp(a)|}.
\end{equation}

\begin{lemma}
	\label{lem: epsilon condition}
	For each $u,v\in S_n$ and $a\in E(n,k)$, we have
	\[
	\epsilon(uv,a)=\epsilon(u,a)\epsilon(v,u^{-1}\cdot a).
	\]
\end{lemma}

For the proof we adapted the argument in
Adin--Postnikov--Roichman~\cite[Section 2.1]{MR2427645}.

\begin{proof}
	Define
	\[
	X[\text{condition}]
	:=
	\begin{cases}
		-1,&\text{if the condition holds},\\
		1,&\text{otherwise}.
	\end{cases}
	\]
	For $1\leq i<j\leq n$ and $u\in S_n$, write
	$\{u(i),u(j)\}_{<}$ for the pair $(u(i),u(j))$ arranged
	in increasing order.
	
	For every $u,v\in S_n$, $a\in E(n,k)$, and
	$1\leq i<j\leq n$, we have
	\[
	\begin{aligned}
		X[(i,j)\in\Inv(vu)\cap\supp(a)]
		={}&X[(i,j)\in\Inv(u)\cap\supp(a)]\\
		&\cdot X[\{u(i),u(j)\}_{<}
		\in\Inv(v)\cap\supp(u\cdot a)].
	\end{aligned}
	\]
	Taking the product over all pairs $(i,j)$ with $i<j$ gives
	\[
	\epsilon(u^{-1}v^{-1},a)
	=
	\epsilon(u^{-1},a)\epsilon(v^{-1},u\cdot a).
	\]
	Replacing $u$ and $v$ by $u^{-1}$ and $v^{-1}$, respectively,
	yields the desired identity.
\end{proof}

For $a=(a_1,\ldots,a_n)\in E(n,k)$, define
\[
I(a):=\{j_1<j_2<\cdots<j_k\},
\qquad a_{j_i}=1\quad (1\leq i\leq k),
\]
and let
\[
e_{I(a)}:=e_{j_1}\wedge e_{j_2}\wedge\cdots\wedge e_{j_k}.
\]

\begin{theorem}
	The following statements hold:
	\begin{enumerate}
		\item $(\rho_\epsilon,\CC[E(n,k)])$ is a twisted permutation representation of $S_n$.
		\item The map $\delta_a\mapsto e_{I(a)}$ induces an isomorphism of $S_n$-representations
		\[
		\CC[E(n,k)]\cong_{S_n}\wedge^k(\CC^n).
		\]
	\end{enumerate}
\end{theorem}

\begin{proof}
	The first assertion follows from Lemma~\ref{lem: epsilon condition}.
	
	The map $\psi:\CC[E(n,k)]\rightarrow\wedge^k(\CC^n)$ defined by $\psi(\delta_a)=e_{I(a)}$ is a vector space isomorphism. It remains to show that $\psi(g\cdot\delta_a)=g\cdot\psi(\delta_a)$ for all $g\in S_n$ and $a\in E(n,k)$. Let $I(a)=\{i_1,\ldots,i_k\}$, where $i_1<i_2<\cdots<i_k$. Then
	\[
	g\cdot\psi(\delta_a)
	=e_{g(i_1)}\wedge e_{g(i_2)}\wedge\cdots\wedge e_{g(i_k)}.
	\]
	Reordering the wedge factors into increasing order gives
	\[
	e_{g(i_1)}\wedge\cdots\wedge e_{g(i_k)}
	=\sgn(\pi)e_{I(g\cdot a)},
	\]
	where $\pi$ is the permutation that sorts the tuple $(g(i_1),\ldots,g(i_k))$. Its sign is determined by the inversion set
	\[
	\{(p,q):p<q,\ g(i_p)>g(i_q)\}.
	\]
	Thus, by the definition of $\epsilon$, we have $\sgn(\pi)=\epsilon(g^{-1},a)$. Consequently,
	\[
	g\cdot\psi(\delta_a)
	=\epsilon(g^{-1},a)e_{I(g\cdot a)}
	=\psi(g\cdot\delta_a).
	\]
	This proves that $\psi$ is an $S_n$-isomorphism.
\end{proof}

\subsection{The Orbit Basis for $\End_{S_n}(\wedge^k(\CC ^n))$}

Regard a pair $(a,b)\in E(n,k)^2$ as the biword 
\begin{equation}
	\label{biword}
	\begin{bmatrix}
		a_1 & \ldots & a_n\\
		b_1 & \ldots & b_n
	\end{bmatrix}
	.
\end{equation}
The action of $S_n$ on $(a,b)$ corresponds to permuting the columns of its biword. Then each $S_n$ orbit  of $E(n,k)^2$ uniquely determined by a biword of the form \ref{biword}, with its columns arranged in reversed lexicographic increasing order. We call such a biword as \emph{canonical biword} of the corresponding orbit. A representative $(a,b)$ of an orbit $O \in S_n \backslash E(n,k)^2$ is called canonical if its associated biword is canonical.

\begin{lemma}
	The set $S_n\backslash E(n,k)_{\epsilon}^2$ consist of two orbits, whose canonical biwords are 
	\begin{displaymath}
		\begin{bmatrix}
			1 & \ldots &1&0 &\ldots & 0\\
			1 & \ldots &1&0 &\ldots & 0\\
			\multicolumn{3}{c}{$\upbracefill$}\\
			\multicolumn{3}{c}{\scriptstyle k}\\
			\noalign{\vspace{-2\normalbaselineskip}}
		\end{bmatrix}
		\quad 
		\text{ and }
		\begin{bmatrix}
			1 & \ldots &1 &1&0 &0 &\ldots & 0\\
			1 & \ldots &1 &0&1 &0 &\ldots & 0\\
			\multicolumn{3}{c}{$\upbracefill$}\\
			\multicolumn{3}{c}{\scriptstyle k-1}\\
			\noalign{\vspace{-2\normalbaselineskip}}
		\end{bmatrix}
	\end{displaymath}
\end{lemma} 
\vspace{1cm}
\begin{proof}
	Let $(a,b)$ be the canonical representative of an orbit $O \in S_n\backslash E(n,k)_{\epsilon}^2$. 
	We claim that the canonical biword of  $(a,b)$ can not contain the following subwords 
	\begin{displaymath}
		\begin{bmatrix}
			0 & 0\\
			1 & 1
		\end{bmatrix}
		\text{ and }
		\begin{bmatrix}
			1 & 1\\
			0 & 0
		\end{bmatrix}.
	\end{displaymath}
	
	On the contrary, suppose either of such subword appear in the canonical biword. Let $i,i+1$ are the column indices  of the subword and let $w=(i,i+1)$.  Then $w \cdot a=a$ and $w \cdot b=b$ but $\epsilon(w^{-1},a)\epsilon(w^{-1},b)=-1$. 
	This contradict the fact $(a,b)$ is $\epsilon$-compatible. This prove the result.

\end{proof}

Let $O$ be the non-trvial orbit which corresponds the representative $(x_O,y_O)$, with $x_O=(1,\ldots ,1, 0,\ldots,0,)$, $y_O=(1,\ldots , 1,0,1,0,\ldots,0)$. Then $T_O$ becomes

\begin{equation}
	\label{eq:integral operator}
	T_O (\delta_y)= \sum_{\{x \in E(n,k) \mid (x,y) \in O\}} \epsilon(g, x) \epsilon(g,y) \delta_x,
\end{equation}
where $g$ is any permutation in $S_n$ which satisfy $g\cdot (x_O,y_O)=(x,y)$.

\begin{corollary}
	\label{cor:2 dim}
	The set $\{Id, T_O\}$ form a basis of $End_{S_n}(\CC[E(n,k)_{\epsilon}]))$.
\end{corollary}

\subsection{Generalized Alternating Tensor Spaces}

Given a vector $\lambda=(\lambda_{1},\lambda_{2},\ldots,\lambda_{\ell})$ of non-negative integers with $\lambda_i \leq n$,
consider the following representation of $S_n$
\[
\wedge^{\lambda} (\CC^n):= \wedge^{\lambda_1} (\CC^n) \otimes \wedge^{\lambda_2} (\CC^n) \otimes \cdots \otimes \wedge^{\lambda_{\ell}} (\CC^n),
\]
where an element of $S_n$ act diagonally on each factor $\wedge^{\lambda_i} (\CC^n)$ as describe in \eqref{eq: wedge action}.

Consider

\[
E(n,\lambda):=\left\lbrace A=
\begin{bmatrix}
	a_{11}       & a_{12} & \dots & a_{1n} \\
	\vdots       & \vdots & \dots & \vdots  \\
	a_{l1}       & a_{l2} & \dots & a_{ln}
\end{bmatrix} 
\mid \sum_j a_{ij} =\lambda_i, \, a_{ij} \in \{0,1\} \right\rbrace.
\]

Note that $\wedge^{\lambda} (\CC^n)$ has a basis indexed by  $E(n,\lambda)$. An element $\sigma \in S_n$ acts on a matrix $A\in E(n,\lambda)$ by its simultanenous action on each row of $A$ as given in \eqref{eq: action}.

 As before, we can twist the action by a map $\epsilon: S_n \times E(n,\lambda) \rightarrow \{1,-1\}$ defined by
\[
\epsilon(w,A)=\prod_{i=1}^{\ell} \epsilon(w,A[i]),
\]
where $A[i]$ denote i-th row of $A$ and $\epsilon(w,A[i])$ is defined in \eqref{eq:sign}.

\begin{lemma}
	\label{lem: epsilon condition 1}
	For each $u,v \in S_n $, $A\in E(n,\lambda)$, we
	have:
	\begin{displaymath}
		\epsilon(uv,A) = \epsilon(u,A)\epsilon(v,u^{-1}\cdot A ).
	\end{displaymath}
\end{lemma}
\begin{proof}
	Apply Lemma~\ref{lem: epsilon condition} row-wise and multiply the resulting identities over all rows of A.
\end{proof}

\begin{theorem}
The map $\rho_{\epsilon}: S_n \rightarrow GL(\CC[E(n,\lambda)])$ defined by 
\[
\rho_{\epsilon}(w)f (A ) = \epsilon(w, A )f (w^{-1}\cdot A )
\]
 is a group homomorphism. 
 
Moreover,

\[
\wedge^{\lambda} (\CC^n) \cong_{S_n} (\rho_{\epsilon}, \CC[E(n,\lambda)]).
\]
\end{theorem}

\subsection{The Orbit Basis for $\End_{S_n}(\wedge^\lambda(\CC^n))$}

By Theorem~\ref{thm:basis}, a basis of $\End_{S_n}(\CC[E(n,\lambda)])$ is indexed by the set $S_n\backslash E(n,\lambda)_{\epsilon}^2$ of $S_n$-orbits in  $E(n,\lambda)^2$ that are $\epsilon$-compatible. We now give a combinatorial description of these orbits.

For $(A,B)\in E(n,\lambda)^2$, let $M(A,B)$ denote the block matrix
\[
\left[\!\begin{array}{c}
	A\\ \hline
	B
\end{array}\!\right]
\]
obtained by placing $B$ below $A$. Then, $S_n$ acts on $E(n,\lambda)^2$ by simultaneously permuting the columns of $A$ and $B$, equivalently, by permuting the columns of $M(A,B)$.

Fix a total order on $\{0,1\}^{2\ell}$, for example the reverse lexicographic order. Every $S_n$-orbit on $E(n,\lambda)^2$ contains a unique representative whose columns are weakly increasing with respect to this order. The corresponding block matrix is called the \emph{canonical block matrix} of the orbit. 

We define \emph{weight} of a column as the sum of its entries. The following result characterizes the orbits in
$S_n\backslash E(n,\lambda)^2_{\epsilon}$.

\begin{lemma}\label{lem:odd col sum}
	Let $O$ be an $S_n$-orbit in $E(n,\lambda)^2$, and  $M(A,B)$ be its canonical block matrix of $O$. Then $O$ is
	$\epsilon$-compatible if and only if every odd-weight column of $M(A,B)$ occurs at most once.
\end{lemma}
\begin{proof}
	Suppose first that $O$ is $\epsilon$-compatible, and let
	$M(A,B)$ be its canonical block matrix. Assume, to the contrary,
	that a column $c$ of odd weight occurs at least twice in $M$.
	Since the columns of $M$ are arranged in weakly increasing order, all
	copies of $c$ occur consecutively. Let $i$ and $i+1$ be the
	positions of two consecutive copies of $c$, and let
	$w=(i,i+1)\in S_n$.
	
	Since the $i$-th and $(i+1)$-st columns of $M$ are identical,
	$w$ fixes both $A$ and $B$. Let $|c|$ denote the weight of $c$, i.e., the sum of its entries.
	The transposition $w$ contributes a factor $-1$ for each row in
	which $c$ contains a $1$. Therefore

	\[
	\epsilon(w;A)\epsilon(w;B)=(-1)^{|c|}=-1,
	\]
 as $|c|$ is odd.
	
	This contradict the $\epsilon$-compatibility of $O$. Thus every
	odd-weight column of $M$ occurs at most once.
	
Conversely, suppose every odd-weight column of $M$ occurs at most once. Let $w\in S_n$ satisfy

\[
w\cdot A=A
\qquad\text{and}\qquad
w\cdot B=B.
\]

Since every such permutation is a product of transpositions exchanging
identical columns, it suffices to verify the compatibility condition for
such transpositions.

Let $w=(i,j)$ be a transposition exchanging two identical columns $c$ of $M$. Since every odd-weight column occurs at most once, any column appearing more than once must have even weight. Hence $|c|$ is even, and

\[
\epsilon(w;A)\epsilon(w;B)=(-1)^{|c|}=1.
\]
 It follows that $O$ is $\epsilon$-compatible.

\end{proof}

Let $\mathcal{B}_{n,\lambda}$ denote the set of multiset partitions of the multiset
\[
\{1^{\lambda_{1}},\ldots,\ell^{\lambda_{\ell}},{1'}^{\lambda_{1}},\ldots,{\ell'}^{\lambda_{\ell}}\}
\] 
with atmost $n$ blocks such that
\begin{enumerate}
		\item Every block contains a given letter at most once,
	\item A block with odd number of entry can occurs at most once.
\end{enumerate}

We call the elements of $\mathcal{B}_{n,\lambda}$ as \emph{restricted multiset partitions}.

\begin{theorem}
	\label{thm:base}
	The algebra $\End_{S_n}(\wedge^{\lambda}(\CC^n))$ has a basis indexed by $\mathcal{B}_{n,\lambda}$.
\end{theorem}

\begin{proof}
By Theorem~\ref{thm:basis}	it suffices to construct a bijection between
 $S_n\backslash E(n,\lambda)_{\epsilon}^2$ and $\mathcal{B}_{n,\lambda}$.
 
 Let $O\in S_n\backslash E(n,\lambda)_{\epsilon}^{2}$, and let
 $M(A,B)$ be the canonical block matrix of $O$. Associate to each
 column
 
 \[
 c=(c_1,\ldots,c_{2\ell})^T
 \]
 
 the block
 
 \[
 \{i : c_i=1 \}\cup \{i' : c_{\ell+i}=1\}.
 \]
In this way, the columns of $M(A,B)$ determine a multiset partition of

\[
\{1^{\lambda_{1}},\ldots,\ell^{\lambda_{\ell}},
	{1'}^{\lambda_{1}},\ldots,{\ell'}^{\lambda_{\ell}}\}.
\]

By Lemma~\ref{lem:odd col sum}, odd-weight columns occur at most once; equivalently, odd-sized blocks occur at most once. Thus we obtain an element of $\mathcal{B}_{n,\lambda}$.

Conversely, every element of $\mathcal{B}_{n,\lambda}$ uniquely determines a canonical block matrix by reversing the above construction. The two maps are clearly inverse to each other, yielding the desired bijection.
\end{proof}
\subsection{On Mixed Tensor Space}
The same framework applies more generally to tensor products of
symmetric and exterior powers. Let
\[
\alpha=(\alpha_1,\ldots,\alpha_r),\qquad
\beta=(\beta_1,\ldots,\beta_s)
\]
be vectors of nonnegative integers with each $\beta_i \leq n$ , and consider
\[
\Sym^\alpha(\CC^n)\otimes\wedge^\beta(\CC^n)
=
\bigotimes_{i=1}^r\Sym^{\alpha_i}(\CC^n)
\otimes
\bigotimes_{j=1}^s\wedge^{\beta_j}(\CC^n).
\]
Its natural basis is indexed by pairs $(A,B)$, where $A$ is a
nonnegative integer matrix with row sums $\alpha$ and $B$ is a
$0/1$ matrix with row sums $\beta$. The symmetric group acts by
simultaneously permuting the columns of $A$ and $B$, while the
alternating factors introduce a twist determined by the signs arising
from reordering the wedge factors. Thus, this space is again a twisted
permutation representation, and the twist-compatible orbit analysis
applies in this setting as well.

Let $\mathcal{B}_{n, \beta}^{\alpha}$ denote the set of multiset
partitions of
\[
\left\{
1^{\alpha_1},\ldots,r^{\alpha_r},
\bar{1}^{\beta_1},\ldots,\bar{s}^{\beta_s},
1'^{\alpha_1},\ldots,r'^{\alpha_r},
\bar{1}'^{\beta_1},\ldots,\bar{s}'^{\beta_s}
\right\}
\]
with at most $n$ blocks, subject to the conditions that
\begin{enumerate}
	\item each block contains each barred letter at most once; and
	\item a block containing an odd number of barred letters occurs at
	most once.
\end{enumerate}
Proceeding as the last sub-section, we recover the following result.
\begin{theorem}{\cite[Theorem 35]{wilson}}
	\label{cor:orbit base}
	The algebra
	\[
	\End_{S_n}\bigl(
	\Sym^\alpha(\CC^n)\otimes\wedge^\beta(\CC^n)
	\bigr)
	\]
	has a basis indexed by $\mathcal{B}_{n, \beta}^{\alpha}$.
\end{theorem}

\section{Twisted Johnson Graphs}
\label{sec:4}
Throughout this section, we assume that $1\leq k<n$.

\begin{definition}[Twisted Johnson graph]
	Let $\binom{[n]}{k}$ denote the set of $k$-subsets of
	$[n]:=\{1,2,\ldots,n\}$.
	
	The \emph{twisted Johnson graph} $\Jnk$ is the signed graph
	with vertex set $\binom{[n]}{k}$, where two vertices $S,T\in\binom{[n]}{k}$
	are adjacent if
	\[
	|S\cap T|=k-1.
	\]
	Let
	\[
	S= (S\cap T)\cup\{a\},\qquad
	T=(S\cap T)\cup\{b\}.
	\]
	 Assign the sign of the edge $\{S,T\}$ by
	\[
	\epsilon(S,T)
	=
	(-1)^{\big|\{u\in S\cap T \mid \min(a,b)<u<\max(a,b)\}\big |}.
	\]
	Equivalently, the edge is colored \textcolor{blue}{blue} if $\epsilon(S,T)=1$ and \textcolor{red}{red} if
	$\epsilon(S,T)=-1$.
\end{definition}

\subsection{The Signed Adjacency Operator}

Let \(\CC\binom{[n]}{k}\) denote the complex vector space with basis
\[
\left \{\delta_S \mid S \in \binom{[n]}{k} \right \}.
\]

The signed adjacency operator
\[
\Ad:\CC\binom{[n]}{k}\longrightarrow
\CC\binom{[n]}{k}
\]
of $\Jnk$ is defined by
\[
\Ad(\delta_S)=
\sum_{\substack{T\in\binom{[n]}{k}\\|S\cap T|=k-1}}
\epsilon(S,T)\,\delta_T.
\]

\begin{figure}[htbp]
	\centering
	\begin{tikzpicture}[
		vertex/.style={
			circle,
			draw=black,
			fill=gray!12,
			inner sep=0.6pt,
			font=\scriptsize
		},
		blue edge/.style={
			draw=blue,
			line width=0.7pt
		},
		red edge/.style={
			draw=red,
			line width=0.7pt
		}
		]
		
		\coordinate (v0) at (0:4.5cm);
		\coordinate (v1) at (36:4.5cm);
		\coordinate (v2) at (72:4.5cm);
		\coordinate (v3) at (108:4.5cm);
		\coordinate (v4) at (144:4.5cm);
		\coordinate (v5) at (180:4.5cm);
		\coordinate (v6) at (216:4.5cm);
		\coordinate (v7) at (252:4.5cm);
		\coordinate (v8) at (288:4.5cm);
		\coordinate (v9) at (324:4.5cm);
		
		\draw[blue edge] (v0) -- (v1);
		\draw[blue edge] (v0) -- (v2);
		\draw[blue edge] (v0) -- (v6);
		\draw[blue edge] (v0) -- (v7);
		
		\draw[blue edge] (v1) -- (v2);
		\draw[blue edge] (v1) -- (v3);
		\draw[blue edge] (v1) -- (v8);
		
		\draw[blue edge] (v2) -- (v4);
		\draw[blue edge] (v2) -- (v5);
		
		\draw[blue edge] (v3) -- (v4);
		\draw[blue edge] (v3) -- (v6);
		\draw[blue edge] (v3) -- (v9);
		
		\draw[blue edge] (v4) -- (v5);
		\draw[blue edge] (v4) -- (v7);
		
		\draw[blue edge] (v5) -- (v8);
		\draw[blue edge] (v5) -- (v9);
		
		\draw[blue edge] (v6) -- (v7);
		\draw[blue edge] (v6) -- (v9);
		
		\draw[blue edge] (v7) -- (v8);
		
		\draw[blue edge] (v8) -- (v9);
		
		\draw[red edge] (v0) -- (v3);
		\draw[red edge] (v0) -- (v4);
		
		\draw[red edge] (v1) -- (v5);
		\draw[red edge] (v1) -- (v6);
		
		\draw[red edge] (v2) -- (v7);
		\draw[red edge] (v2) -- (v8);
		
		\draw[red edge] (v3) -- (v5);
		
		\draw[red edge] (v4) -- (v9);
		
		\draw[red edge] (v6) -- (v8);
		
		\draw[red edge] (v7) -- (v9);
		
		\node[vertex] at (v0) {$\{1,2,3\}$};
		\node[vertex] at (v1) {$\{1,2,4\}$};
		\node[vertex] at (v2) {$\{1,2,5\}$};
		\node[vertex] at (v3) {$\{1,3,4\}$};
		\node[vertex] at (v4) {$\{1,3,5\}$};
		\node[vertex] at (v5) {$\{1,4,5\}$};
		\node[vertex] at (v6) {$\{2,3,4\}$};
		\node[vertex] at (v7) {$\{2,3,5\}$};
		\node[vertex] at (v8) {$\{2,4,5\}$};
		\node[vertex] at (v9) {$\{3,4,5\}$};
		
	\end{tikzpicture}
	\caption{The twisted Johnson graph $\tilde{J}(5,3)$.}
	\label{fig:twisted-johnson}
\end{figure}
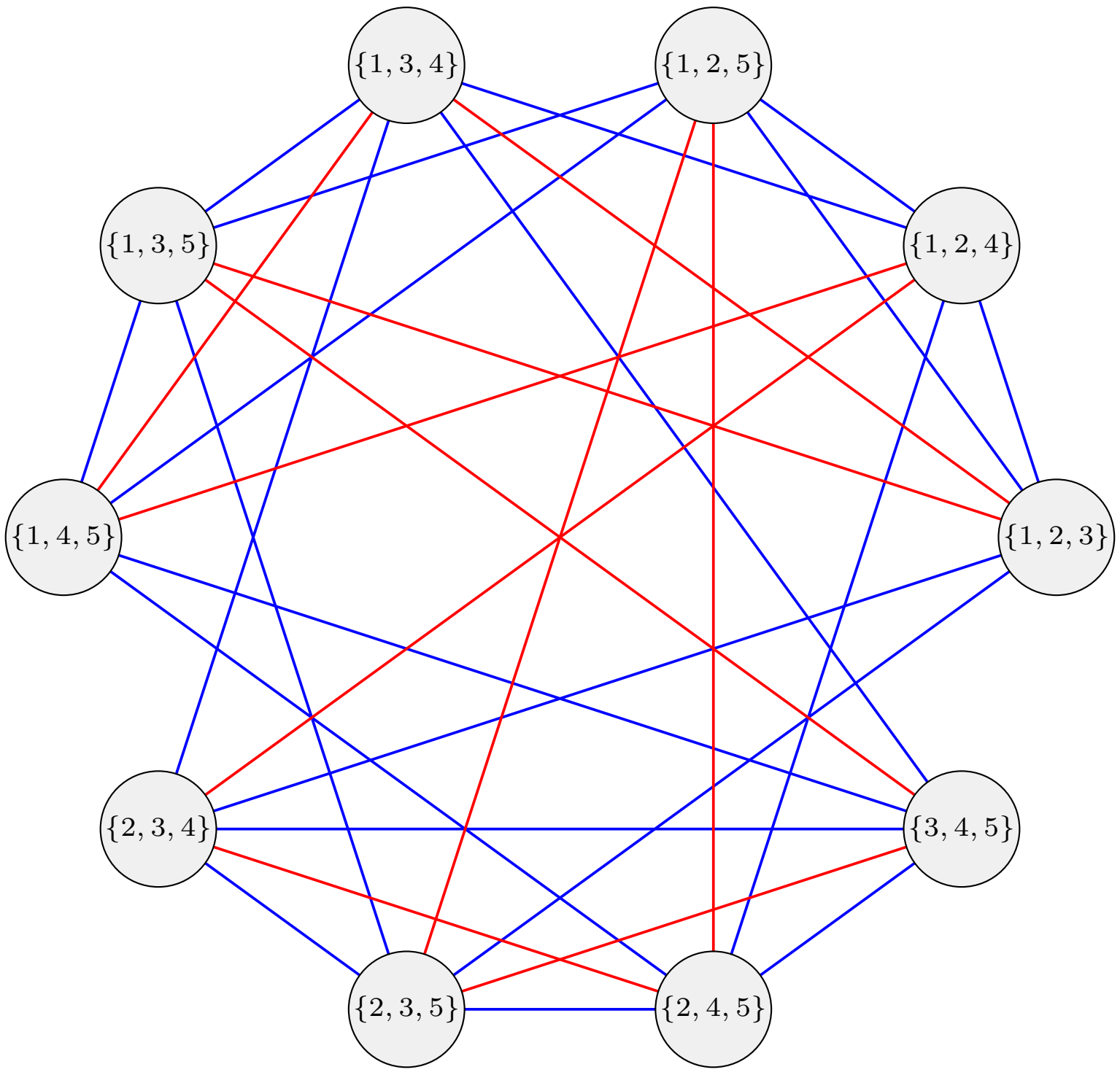

\begin{example}
	Figure~\ref{fig:twisted-johnson} depicts the twisted Johnson graph
	$\tilde{J}(5,3)$. Reading the signs from the colored edges adjacent
	to $\{1,2,3\}$ gives
	
	\[
	\begin{aligned}
		\Ad(\delta_{\{1,2,3\}})
		={}&
		\delta_{\{1,2,4\}}
		+\delta_{\{1,2,5\}}
		-\delta_{\{1,3,4\}}
		-\delta_{\{1,3,5\}}\\
		&+\delta_{\{2,3,4\}}
		+\delta_{\{2,3,5\}}.
	\end{aligned}
	\]
	
\end{example}

Observe that we have a natural isomorphism of the following $S_n$-modules through identifying subsets with binary vectors:
\[
\CC\binom{[n]}{k} \cong_{S_n} \CC[E(n,k)].
\]

Through this identification, the orbit representatives
\[
x_O=(1,\ldots,1,0,\ldots,0),\qquad
y_O=(1,\ldots,1,0,1,0,\ldots,0)
\]
involved in the integral operator $T_O$ (Equation~\ref{eq:integral operator}) correspond to
\[
X_O=\{1,\ldots,k\},\qquad
Y_O=\{1,\ldots,k-1,k+1\}.
\]

Hence the non-trivial orbit $O$ is precisely the set of all edges of $\Jnk$:
\[
\left \{(X,Y)\in\binom{[n]}{k}^2 : |X\cap Y|=k-1.\right \}
\]

Under the above identification, \eqref{eq:integral operator} becomes 
\[ 
T_O (\delta_Y)=
\sum_{\substack{X\in\binom{[n]}{k}\\|X\cap Y|=k-1}}
\epsilon(g,X)\epsilon(g,Y)\,\delta_X,
\]
where $g$ is any permutation in $S_n$ satisfying $g\cdot (X_O,Y_O)=(X,Y)$.

\begin{theorem}
	\label{thm:signed adj}
	The signed adjacency operator of
	$\Jnk$ is the integral operator $T_O$.
\end{theorem}
\begin{proof}
	
It is enough to prove that
\[
\epsilon(g,X)\epsilon(g,Y)=\epsilon(X,Y),
\]
where $g\in S_n$ satisfies $g(X_O)=X$ and $g(Y_O)=Y$.

	 Write
	\[
	X=U\cup\{a\},\qquad
	Y=U\cup\{b\},
	\]
	where $U=X\cap Y$. Note that
	\[
	g^{-1}(U)=X_O\cap Y_O=\{1,\ldots,k-1\},\qquad
	g^{-1}(a)=k,\qquad
	g^{-1}(b)=k+1,
	\]
	For a subset $Z\subseteq[n]$, let
	\[
	\Inv_Z(g):=\Inv(g)\cap(Z\times Z).
	\]
	
	Since
	\[
	|\Inv_X(g^{-1})|
	=
	|\Inv_U(g^{-1})|
	+
	\Bigl|
	\Inv(g^{-1})
	\cap
	\{(a,u),(u,a):u\in U\}
	\Bigr|,
	\]
	and similarly,
	\[
	|\Inv_Y(g^{-1})|
	=
	|\Inv_U(g^{-1})|
	+
	\Bigl|
	\Inv(g^{-1})
	\cap
	\{(b,u),(u,b):u\in U\}
	\Bigr|,
	\]
	the common contribution $|\Inv_U(g^{-1})|$ cancels modulo $2$. Hence
	\[
	\epsilon(g,X)\epsilon(g,Y)
	\]
is determined by
	\[
	\Bigl|
	\Inv(g^{-1})
	\cap
	\{(a,u),(u,a):u\in U\}
	\Bigr|
	+
	\Bigl|
	\Inv(g^{-1})
	\cap
	\{(b,u),(u,b):u\in U\}
	\Bigr|.
	\]
	Without loss of generality, assume that $a<b$. For each $u\in U$, we distinguish three cases.
	
	\begin{itemize}
		\item If $u<a<b$, then the relevant ordered pairs are $(u,a)$ and $(u,b)$.
		Since
		\[
		g^{-1}(u)<g^{-1}(a)<g^{-1}(b),
		\]
		neither pair is an inversion. Hence the total contribution is $0$.
		\item If $a<b<u$, then the relevant ordered pairs are $(i,u)$ and $(j,u)$.
		Since
		\[
		g^{-1}(a)>g^{-1}(u),\qquad
		g^{-1}(b)>g^{-1}(u),
		\]
		both pairs are inversions. Hence the total contribution is
		$0 \pmod2$.
		\item If $a<u<b$, then the relevant ordered pairs are $(a,u)$ and $(u,b)$.
		Now
		\[
		g^{-1}(a)>g^{-1}(u),
		\]
		so $(a,u)$ is an inversion, whereas
		\[
		g^{-1}(u)<g^{-1}(b),
		\]
		so $(u,b)\notin\Inv(g^{-1})$. Hence the total contribution is
		$1\pmod2$.
		\end{itemize}
		Thus
		\[
		\epsilon(g,X)\epsilon(g,Y)
		=
		(-1)^{|\{u\in U\mid a<u<b\}|}=\epsilon(X,Y).
		\]

\end{proof}

\begin{theorem}[Structure Constants]
	\label{thm:structure-constants wedge}
	For every positive integer $n$, the integral operator
	$T_O$ satisfies
	\[
	T_O^2
	=
	k(n-k)\,I
	+
	(n-2k)\,T_O.
	\]
	
\end{theorem}

	\begin{proof}

		By Corollary~\ref{cor:2 dim}, $\{I,T_O\}$ is a basis of $\End_{S_n}(\wedge^k(\CC^n))$, so we can write
		
		\[
		T_O^2=a(k,n)I+b(k,n)T_O,
		\]
		for some scalars $a(k,n)$ and $b(k,n)$.

		Let $ N(X)$ denote the set of neighbours of the vertex $X$. By definition of $T_O$ we have
		\[
		T_O^2(\delta_X)
		=
		\sum_{Z\in N(X)}
		\epsilon(X,Z)
		(\sum_{Y\in N(Z)}
		\epsilon(Z,Y)\delta_Y).
		\]
	
		Grouping together all two-step walks from $X$ having the same terminal
		vertex $Y$, we obtain
		\[
		T_O^2(\delta_X)
		=
		\sum_Y
		\left(
		\sum_{Z\in N(X)\cap N(Y)}
		\epsilon(X,Z)\epsilon(Z,Y)
		\right)\delta_Y.
		\]
		
		On the other hand,
		\[
		T_O^2(\delta_X)
		=
		a(k,n)\delta_X
		+
		b(k,n)
		\sum_{Y\in N(X)}
		\epsilon(X,Y)\delta_Y.
		\]
		Comparing the coefficient of $\delta_X$ gives
		\[
		a(k,n)
		=
		\sum_{Z\in N(X)}
		\epsilon(X,Z)\epsilon(Z,X)= |N(X)|=k(n-k).
		\]
		Likewise, if $Y$ is adjacent to $X$, then comparing the coefficient of
		$\delta_Y$ gives
		\begin{equation}
			\label{eq:bkn}
		b(k,n)\epsilon(X,Y)
		=
		\sum_{Z\in N(X)\cap N(Y)}
		\epsilon(X,Z)\epsilon(Z,Y).
		\end{equation}
		
		Since $T_O$ commutes with the $S_n$-action, so does $T_O^2$. That is,
		\[
		T_O^2(\delta_{g\cdot X})=g\cdot (T_O^2(\delta_X))
		\]
		for every $g\in S_n$. Hence $b(k,n)$ in Equation~\ref{eq:bkn} depend only on the $S_n$-orbit of the ordered pair $(X,Y)$. Therefore, it is enough to take
		\[
		X=X_O=\{1,\ldots,k\},
		\qquad
		Y=Y_O=\{1,\ldots,k-1,k+1\}.
		\]
		
	 Since $\epsilon(X_O,Y_O)=1$, the Equation~\ref{eq:bkn} reduced to
		\[
		b(k,n)
		=
		\sum_{Z\in N(X_O)\cap N(Y_O)}
		\epsilon(X_O,Z)\epsilon(Z,Y_O).
		\]
	Since $X_O\cap Y_O=[k-1]$ every common neighbour $Z$ in  $N(X_O)\cap N(Y_O)$ either contains $[k-1]$ or omits exactly one element from $[k-1]$. Thus, the common neighbours of $X_O$ and $Y_O$ are given by
	\[
	Z_\ell =
	\begin{cases}
		\{1,\ldots,\widehat{\ell},\ldots,k-1,k,k+1\},
		& 1\leq \ell\leq k-1,\\[2pt]
		\{1,\ldots,k-1,\ell\},
		& k+2\leq \ell\leq n.
	\end{cases}
	\]
For $1\leq j\leq k-1$, we have
\[
X_O\setminus Z_j=\{j\},\qquad
Z_j\setminus X_O=\{k+1\},\qquad
X_O\cap Z_j=\{1,\ldots,\widehat{j},\ldots,k-1,k\}.
\]
It follows that
\[
\epsilon(X_O,Z_j)=(-1)^{k-j},
\qquad
\epsilon(Z_j,Y_O)=(-1)^{k-j-1},
\]
and hence
\[
\epsilon(X_O,Z_j)\epsilon(Z_j,Y_O)=-1.
\]

On the other hand, for $k+2\leq i\leq n$, we have
\[
X_O\cap Z_i=[k-1].
\]
Since no element of this intersection lies strictly between the exchanged elements $k$ and $i$, we obtain
\[
\epsilon(X_O,Z_i)\epsilon(Z_i,Y_O)=1.
\]

Consequently,
\[
\begin{aligned}
	b(k,n)
	&=\sum_{i=k+2}^{n}\epsilon(X_O,Z_i)\epsilon(Z_i,Y_O)
	+\sum_{j=1}^{k-1}\epsilon(X_O,Z_j)\epsilon(Z_j,Y_O)\\
	&=(n-k-1)-(k-1)\\
	&=n-2k,
\end{aligned}
\]
which completes the proof.
	\end{proof}

\subsection{Spectrum of the Twisted Johnson Graph}
The structure relation
\[
T_O^2
=
k(n-k)\,I
+
(n-2k)\,T_O
\]
implies that the only possible eigenvalues of $T_O$ are $n-k$ and $-k$. In this section, we construct explicit eigenspaces corresponding to these eigenvalues and thereby describing the full spectrum of $T_O$.

For each $(k-1)$–subset $U$ of $[n-1]$, define
\[
f_U = \sum_{x \in {[n] \setminus U}} \sgn(U,x) 
\delta_{U_x},
\]	
where 
\[
\sgn(U,x)=(-1)^{|\{u \in U : u < x\}|} \text{ and }  U_x= U \cup \{x\}.
\]
\begin{theorem}
	\label{thm:spec1}
The family
	\[
	 \left \{ f_U \mid U \in \binom{[n-1]}{k-1} \right \}
	\]
	form the eigenspace corresponding to the eigen value $(n-k)$.
\end{theorem}

\begin{proof}
	By linearity of $T_O$,
	\[
	T_O f_U = 
	\sum_{x\in [n] \setminus U} \sgn(U,x) \sum_{Y \in N(U_x)}\ \epsilon(Y,U_x)\, \delta_Y.
	\]
	
	We distinguish two cases according to  $|Y\cap U|$.
	For each case, we analyze the coefficient of $\delta_Y$ separately.

	\medskip\noindent\textbf{Case (I):  $|Y\cap U|=k-2$.}
	Note that this case does not arise when $k=1$. When $k\geq 2$,
	 there is a unique element $u_0\in U\setminus Y$ and two distinct elements
	$y_1,y_2\in Y\setminus U$. Thus
	\[
	Y=(U\setminus\{u_0\})\cup\{y_1,y_2\}.
	\]
	The only sets of the form $U_x$ adjacent to $Y$ are
	$U_{y_1}$ and $U_{y_2}$.
	Hence the coefficient of $\delta_Y$ in $T_Of_U$ is
	\[
	\sgn(U,y_1)\epsilon(U_{y_1},Y)
	+
	\sgn(U,y_2)\epsilon(U_{y_2},Y).
	\]
	
	Let the parity exponents of the two summands be
	\[
	e(y_1)
	=
	|\{u\in U:u<y_1\}|
	+
	|\{t\in U_{y_1}\cap Y:\min(u_0,y_2)<t<\max(u_0,y_2)\}|,
	\]
	and
	\[
	e(y_2)
	=
	|\{u\in U:u<y_2\}|
	+
	|\{t\in U_{y_2}\cap Y:\min(u_0,y_1)<t<\max(u_0,y_1)\}|.
	\]
	We claim that
	\[
	e(y_1)\equiv e(y_2)+1\pmod2.
	\]
	Assuming $y_1<y_2$, it suffices to consider the three possible relative
	orderings of $u_0$, $y_1$, and $y_2$.
	
	If $u_0<y_1<y_2$, let
	\[
	A=\{u\in U:u_0<u<y_1\},
	\qquad
	B=\{u\in U:y_1<u<y_2\}.
	\]
	Then
	\[
	e(y_1)=(|A|+1)+(|A|+|B|+1),
	\]
	while
	\[
	e(y_2)=(|A|+|B|+1)+|A|.
	\]
	Hence
	\[
	e(y_1)\equiv e(y_2)+1\pmod 2.
	\]

	Similarly, in the remaining two cases, one obtains
	\[
	e(y_1)=(|A|+1)+(|B|+1),
	\qquad
	e(y_2)=(|A|+|B|+1)+|A|,
	\]
	where
	\[
	A=\{u\in U:y_1<u<u_0\},
	\qquad
	B=\{u\in U:u_0<u<y_2\},
	\]
	if $y_1<u_0<y_2$, and
	\[
	A=\{u\in U:y_1<u<y_2\},
	\qquad
	B=\{u\in U:y_2<u<u_0\},
	\]
	if $y_1<y_2<u_0$. In both cases,
	\[
	e(y_1)\equiv e(y_2)+1\pmod2.
	\]
	
	Thus the two contributions have opposite signs and cancel. Therefore every $\delta_Y$ with $|Y\cap U|=k-2$
	has coefficient zero in $T_Of_U$.

\medskip\noindent\textbf{Case (II): $|Y\cap U|=k-1$.}

Write $Y=U\cup\{y\}$, where $y\notin U$. A set $U_x$ is adjacent to
$Y$ precisely when $x\neq y$, so the coefficient of $\delta_Y$ in $T_Of_U$ is
\[
\sum_{\substack{x\notin U\\ x\neq y}}
\sgn(U,x)\,\epsilon(Y,U_x).
\]

Define
\[
e(x,y)
=
|\{u\in U:u<x\}|
+
|\{u\in U:\min(x,y)<u<\max(x,y)\}|.
\]

If $x<y$, then the two counted sets are disjoint and their union is
$\{u\in U:u<y\}$. Hence
\[
e(x,y)=|\{u\in U:u<y\}|.
\]

If $x>y$, then
\[
\{u\in U:u<x\}
=
\{u\in U:u<y\}
\sqcup
\{u\in U:y<u<x\},
\]
and therefore
\[
e(x,y)
=
|\{u\in U:u<y\}|
+
2|\{u\in U:y<u<x\}|
\equiv
|\{u\in U:u<y\}|
\pmod2.
\]

Thus, in either case,
\[
e(x,y)\equiv |\{u\in U:u<y\}|\pmod2,
\]
and hence
\[
\sgn(U,x)\epsilon(Y,U_x)
=
(-1)^{e(x,y)}
=
(-1)^{|\{u\in U:u<y\}|}
=
\sgn(U,y).
\]

Therefore every $x\neq y$ contributes the same sign, namely
$\sgn(U,y)$. Since there are exactly $n-k$ choices of
$x\notin U$ with $x\neq y$, the coefficient of $\delta_Y$ in $T_Of_U$ is
\[
(n-k)\,\sgn(U,y),
\]
which is precisely the coefficient of $\delta_Y$ in $(n-k)f_U$.

Combining Cases (I) and (II), we conclude that
\[
T_Of_U=(n-k)f_U.
\]
Since $U$ was arbitrary among the $(k-1)$-subsets of $[n-1]$, the family
\[
\left \{f_U \mid U \in \binom{[n-1]}{k-1} \right \}
\]
spans an eigenspace of $T_O$ corresponding to the eigenvalue $n-k$.
\end{proof}

Now we construct eigenvectors corresponding to the eigenvalue $-k$. For each subset $S=\{s_1<\cdots<s_k\}$ of $\{2,3,\ldots,n\}$, let
\[
\tilde{S}=\{s_0,s_1,\ldots,s_k\}, s_0=1 \text{ and } S_i=\tilde{S}\setminus\{s_i\}.
\]
Define the vector  $g_S \in \CC \binom{[n]}{k}$ by
\[
g_S=\sum_{i=0}^{k}(-1)^i\delta_{S_i}.
\]
\begin{theorem}
	\label{thm:spec2}
	The family
	\[
	\left\{
	g_S:
	S\in\binom{\{2,\ldots,n\}}{k}
	\right\}
	\]
	forms a basis for the eigenspace of $T_O$ corresponding to the eigenvalue $-k$.
\end{theorem}
\begin{proof}
By linearity,
\[
T_O (g_S)
=
\sum_{i=0}^{k}
(-1)^i
\sum_{Y\in N(S_i)}
\epsilon(S_i,Y)\delta_Y.
\]
Thus, every basis vector $\delta_Y$ appearing in the expansion of
$T_O(g_S)$ corresponds to a neighbour of some $S_i$. There are two
possibilities.

\medskip\noindent\textbf{Case (I):} $Y=S_j$ for some $0\le j\le k$.

Observe that $S_j$ is adjacent to $S_i$ for every $i\neq j$. Hence the
coefficient of $\delta_{S_j}$ in $T_O(g_S)$ is
\[
\sum_{i\ne j}(-1)^i\epsilon(S_i,S_j).
\]

Without loss of generality, assume $i<j$. Then
\[
S_i\setminus S_j=\{s_j\},
\qquad
S_j\setminus S_i=\{s_i\},
\quad 
\text{and }
S_i\cap S_j
=
\tilde S\setminus\{s_i,s_j\}.
\]

Since there are exactly $j-i-1$ elements of $S_i\cap S_j$ strictly between $s_i$ and $s_j$, we get

\[
\epsilon(S_i,S_j)
=
(-1)^{j-i-1}.
\]

 Therefore, the coefficient of $\delta_{S_j}$ in $T_O(g_S)$ is

\[
\sum_{j \neq i}(-1)^i\epsilon(S_i,S_j)
=-k (-1)^{j},
\]

which is $-k$ times the coefficient of $\delta_{S_j}$ in $g_S$.

\medskip\noindent\textbf{Case (II):} $Y$ is not of the form $S_j$ for any $j$. Then necessarily

\[
Y=\tilde{S}\setminus\{s_i,s_j\}\cup\{x\},
\]
for some $i<j$ and $x\notin\tilde{S}$.

In that case, $Y$ is adjacent only to $S_i$ and $S_j$ as $|Y\cap S_\ell|=k-2$ 
for every $\ell\notin\{i,j\}$. Hence the coefficient of
$\delta_Y$ in $T_O(g_S)$ is
\[
(-1)^i\epsilon(S_i,Y)
+
(-1)^j\epsilon(S_j,Y).
\]
Let
\[
C=\tilde S\setminus\{s_i,s_j\},
\]
and
\[
A
=
\{t\in C:\min(s_j,x)<t<\max(s_j,x)\},
\qquad
B
=
\{t\in C:\min(s_i,x)<t<\max(s_i,x)\}.
\]
Then
\[
\epsilon(S_i,Y)=(-1)^{|A|},
\qquad
\epsilon(S_j,Y)=(-1)^{|B|}.
\]

We claim that
\[
i+|A|\equiv j+|B|+1\pmod2.
\]
There are three possibilities.

\begin{itemize}
	\item If $x<s_i<s_j$, then
	\[
	|A|=|B|+j-i-1,
	\]
	and hence
	\[
	i+|A|
	=
	i+|B|+j-i-1
	\equiv
	j+|B|+1
	\pmod2.
	\]
	
	\item If $s_i<x<s_j$, then
	\[
	|A|+|B|=j-i-1,
	\]
	and hence
	\[
	i+|A|
	\equiv
	i+j-i-1-|B|
	\equiv
	j+|B|+1
	\pmod2.
	\]
	
	\item If $s_i<s_j<x$, then
	\[
	|B|=|A|+j-i-1,
	\]
	and hence
	\[
	j+|B|
	=
	j+|A|+j-i-1
	\equiv
	i+|A|+1
	\pmod2.
	\]

\end{itemize}

This proves the claim. Consequently,
\[
(-1)^i\epsilon(S_i,Y)
+
(-1)^j\epsilon(S_j,Y)
=
0.
\]
Hence the coefficient of $\delta_Y$ in $T_O(g_S)$ is zero.

Combining Cases~(I) and~(II), we conclude that
\[
T_O(g_S)=-kg_S.
\]

\end{proof}

\section{Automorphism of Twisted Johnson Graphs}
\label{sec:automorphism}
For a signed graph, an automorphism is a bijection of its
vertex set that preserves adjacency and edge signs, see~\cite[Section~2]{MR2899889}.

\begin{definition}
	An automorphism of $\tilde{J}(n,k)$ is a bijection
	\[
	\psi:\binom{[n]}{k}\longrightarrow\binom{[n]}{k}
	\]
	such that, for all $A,B\in\binom{[n]}{k}$,
	\[
	|\psi(A)\cap\psi(B)|=|A\cap B|
	\]
	and, whenever $A$ and $B$ are adjacent,
	\[
	\epsilon(\psi(A),\psi(B))=\epsilon(A,B).
	\]
	We denote by $\Aut(\tilde{J}(n,k))$
	the group of all automorphisms of $\tilde{J}(n,k)$.
\end{definition}
\begin{proposition}
	$\Aut(\tilde{J}(n,k))$ is a subgroup of $S_n$.
\end{proposition}

\begin{proof}
	 The automorphism group of
	the Johnson graph $J(n,k)$  is well known (see ~\cite[Theorem 9.1.2]{MR1002568} for a proof):
	\[
	\Aut(J(n,k))=
	\begin{cases}
		S_n, & \text{if } n\neq 2k,\\
		S_n\times \ZZ_2, & \text{if } n=2k.
	\end{cases}
	\]
	When $n=2k$, the additional factor $\ZZ_2$ is generated
	by the complementation map $\psi:S\mapsto S^c$, which is not
	induced by an element of $S_n$.
	
	Since
	$\Aut(\tilde{J}(n,k))
	\leq \Aut(J(n,k))$,
	it remains to show that $\psi$ is not an automorphism of
	$\tilde{J}(n,k)$ when $n=2k$ and $k>1$.
	
	For $k=2$, take $A=\{1,2\}$ and $B=\{1,4\}$. For
	$k\geq 3$, take
	\[
	A=\{1,2,\ldots,k-1,k+1\},\qquad
	B=\{1,2,\ldots,k-1,k+3\}.
	\]
	In both cases, $A$ and $B$ are adjacent, and the edge-sign
	formula gives
	\[
	\epsilon(A,B)=1,\qquad
	\epsilon(A^c,B^c)=-1.
	\]
	Thus $\psi$ does not preserve edge signs and hence is not an
	automorphism of $\tilde{J}(n,k)$.
	Therefore,
	$\Aut(\tilde{J}(n,k))\leq S_n$.
\end{proof}

We now determine which permutations in $S_n$ induce
automorphisms of $\tilde{J}(n,k)$.

 For distinct $a,b\in[n]$, let
 \[
 I(a,b):=\{c\in[n]:\min(a,b)<c<\max(a,b)\}.
 \]
 Thus, $I(a,b)$ consists of the elements lying strictly between
 $a$ and $b$ in the natural linear order on $[n]$.
 
 \begin{lemma}
 	\label{lem:interval}
 	Let $2\leq k\leq n-2$ and let $\pi\in \Aut(\tilde{J}(n,k))$. For any
 	distinct $a,b\in[n]$, put
 	\[
 	X=[n]\setminus\{a,b\},
 	\qquad
 	X'=[n]\setminus\{\pi(a),\pi(b)\}.
 	\]
 	Then
 	\[
 	\pi(I(a,b))=
 	\begin{cases}
 		I(\pi(a),\pi(b)), & \text{if $k$ is even},\\[2mm]
 		I(\pi(a),\pi(b))
 		\text{ or }X'\setminus I(\pi(a),\pi(b)),
 		& \text{if $k$ is odd}.
 	\end{cases}
 	\]
 \end{lemma}
 
 \begin{proof}
 	For each $c\in X$, define
 	\[
 	p(c)=
 	\begin{cases}
 		1,&c\in I(a,b),\\
 		0,&c\notin I(a,b),
 	\end{cases}
 	\qquad
 	q(c)=
 	\begin{cases}
 		1,&\pi(c)\in I(\pi(a),\pi(b)),\\
 		0,&\pi(c)\notin I(\pi(a),\pi(b)).
 	\end{cases}
 	\]
 	
 	For any $(k-1)$-element subset $C\subseteq X$, the vertices
 	$C\cup\{a\}$ and $C\cup\{b\}$ are adjacent. By the edge-sign
 	formula, we have
 	\[
 	\epsilon(C\cup\{a\},C\cup\{b\})
 	=(-1)^{\sum_{c\in C}p(c)}
 	\]
 	and
 	\[
 	\epsilon(\pi(C)\cup\{\pi(a)\},\pi(C)\cup\{\pi(b)\})
 	=(-1)^{\sum_{c\in C}q(c)}.
 	\]
 	Since $\pi$ preserves edge signs, it follows that
 	\[
 	\sum_{c\in C}p(c)\equiv
 	\sum_{c\in C}q(c)\pmod 2.
 	\]
 	Set $r(c)=p(c)+q(c)\pmod 2$. Then
 	\[
 	\sum_{c\in C}r(c)\equiv0\pmod 2
 	\]
 	for every $(k-1)$-element subset $C$ of $X$.
 	
 	We first show that $r$ is constant on $X$. Let $c,d\in X$
 	be distinct. Since
 	\[
 	|X\setminus\{c,d\}|=n-4\geq k-2,
 	\]
 	we can choose a $(k-2)$-element subset
 	$D\subseteq X\setminus\{c,d\}$. Applying the preceding
 	congruence to $C=D\cup\{c\}$ and $C=D\cup\{d\}$, respectively,
 	gives
 	\[
 	\sum_{x\in D}r(x)+r(c)\equiv0\pmod 2,
 	\qquad
 	\sum_{x\in D}r(x)+r(d)\equiv0\pmod 2.
 	\]
 	Subtracting these congruences yields
 	$r(c)\equiv r(d)\pmod 2$. Thus $r$ is constant on $X$.
 	
 	Now, since $r$ is constant, the congruence for any
 	$(k-1)$-element subset $C\subseteq X$ gives
 	\[
 	(k-1)r(c)\equiv0\pmod 2.
 	\]
 	If $k$ is even, then $k-1$ is odd, so $r\equiv0$.
 	If $k$ is odd, then $k-1$ is even, so either
 	$r\equiv0$ or $r\equiv1$.
 	
 	If $r\equiv0$, then $p(c)=q(c)$ for every $c\in X$.
 	Thus, for each $c\in X$,
 	\[
 	c\in I(a,b)
 	\iff
 	\pi(c)\in I(\pi(a),\pi(b)).
 	\]
 	Since $\pi$ maps $X$ bijectively onto $X'$, this gives
 	\[
 	\pi(I(a,b))=I(\pi(a),\pi(b)).
 	\]
 	
 	On the other hand, if $r\equiv1$, then $p(c)=1-q(c)$
 	for every $c\in X$. Consequently,
 	\[
 	c\in I(a,b)
 	\iff
 	\pi(c)\notin I(\pi(a),\pi(b)),
 	\]
 	and hence
 	\[
 	\pi(I(a,b))=X'\setminus I(\pi(a),\pi(b)).
 	\]
 	This completes the proof.
 \end{proof}

\begin{figure}[ht]
	\label{fig:cycle-interval}
	\centering
	\begin{tikzpicture}[
		vertex/.style={
			circle, draw, fill=white,
			minimum size=7mm, inner sep=1pt,
			font=\small
		},
		original/.style={blue!75!black, very thick},
		alternative/.style={red!75!black, very thick, dashed}
		]
		
		\begin{scope}
			\coordinate (a) at (135:1.5);
			\coordinate (b) at (45:1.5);
			
			\draw[gray!65] (0,0) circle (1.5);
			\draw[original] (a) arc[start angle=135,end angle=45,radius=1.5];
			
			\node[vertex] at (a) {$a$};
			\node[vertex] at (b) {$b$};

		\end{scope}
		
		\draw[->, thick] (2.0,0) -- (3.25,0)
		node[midway, above] {$\pi$};
		
		\begin{scope}[xshift=5.5cm]
			\coordinate (pa) at (135:1.5);
			\coordinate (pb) at (45:1.5);
			
			\draw[gray!65] (0,0) circle (1.5);
			
			\draw[original] (pa) arc[start angle=135,end angle=45,radius=1.5];
			\draw[alternative] (pb) arc[start angle=45,end angle=-225,radius=1.5];
			
			\node[vertex] at (pa) {$\pi(a)$};
			\node[vertex] at (pb) {$\pi(b)$};

		\end{scope}
		
	\end{tikzpicture}
	\caption{The cycle $C_n$ and its image under $\pi$. The blue
		path represents the path with internal vertex set $I(a,b)$
		in the left-hand cycle and its corresponding path with
		internal vertex set $I(\pi(a),\pi(b))$ in the right-hand
		cycle. The red dashed path represents the complementary
		path between $\pi(a)$ and $\pi(b)$ in the right-hand cycle.}
\end{figure}
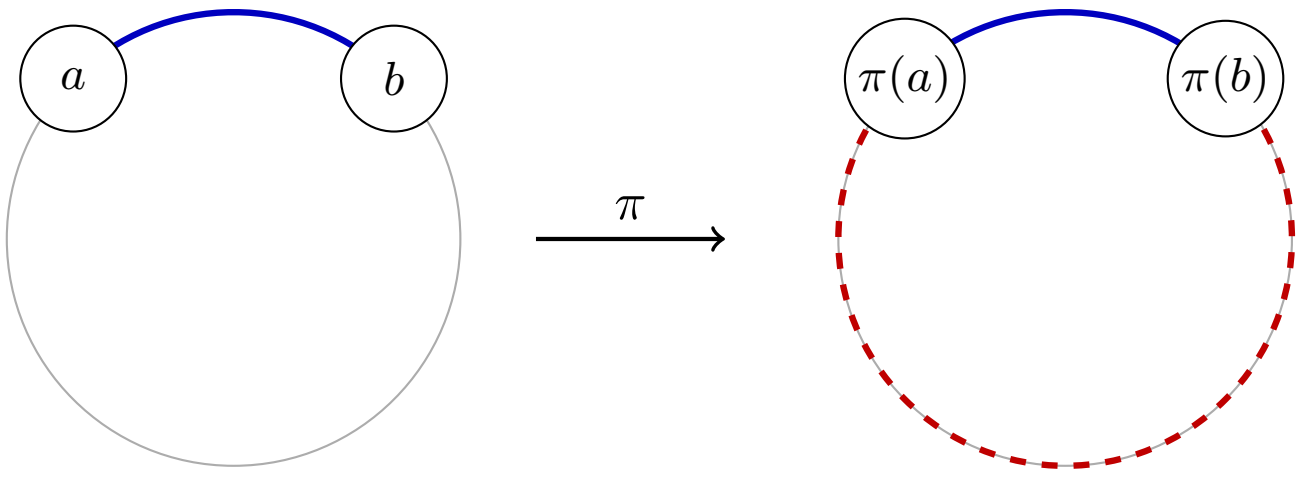

 \begin{remark}
 	The interval lemma admits a natural interpretation in the
 	\textbf{cycle graph $C_n$}, with vertices $1,\ldots,n$ in natural increasing order.
 	As illustrated in Figure~\ref{fig:cycle-interval}, a
 	sign-preserving automorphism $\pi$ maps the path with internal
 	vertex set $I(a,b)$ onto the corresponding path when $k$ is
 	even, while either of the two paths joining $\pi(a)$ and
 	$\pi(b)$ may occur when $k$ is odd.
 \end{remark}

 \begin{theorem}
 	\label{thm:even}
 	Let $2\leq k\leq n-2$ be even. Then
 	\[
 	\Aut(\tilde{J}(n,k))=\langle \rho\rangle\cong \ZZ_2,
 	\]
 	where $\rho\in S_n$ is the reversal permutation
 	$\rho(i)=n+1-i$.
 \end{theorem}
 
 \begin{proof}
 	Let $\pi\in \Aut(\tilde{J}(n,k))$. By Lemma~\ref{lem:interval},
 	\[
 	\pi(I(a,b))=I(\pi(a),\pi(b))
 	\]
 	for all distinct $a,b\in[n]$. In particular, taking
 	$a=1$ and $b=n$, we obtain
 	\[
 	\pi(\{2,\ldots,n-1\})
 	=I(\pi(1),\pi(n)).
 	\]
 	Since the left-hand side has $n-2$ elements, it follows that
 	$\{\pi(1),\pi(n)\}=\{1,n\}$.
 	
 	Suppose first that $\pi(1)=1$ and $\pi(n)=n$. For
 	$1<i<j\leq n$, we have $i\in I(1,j)$, and hence
 	\[
 	\pi(i)\in I(1,\pi(j)).
 	\]
 	Thus $\pi(i)<\pi(j)$, so $\pi$ is increasing. Therefore
 	$\pi(i)=i$ for all $i\in[n]$.
 	
 	If instead $\pi(1)=n$ and $\pi(n)=1$, the same argument
 	shows that $\pi$ is decreasing. Hence
 	$\pi(i)=n+1-i$ for all $i\in[n]$.
 	
 	Conversely, the identity and the reversal preserve the
 	intervals, and hence preserve the edge signs by the
 	edge-sign formula. Thus
 	\[
 \Aut(\tilde{J}(n,k))=\{\mathrm{id},\rho\}\cong \ZZ_2.
 	\]
 \end{proof}

 \begin{theorem}
 	\label{thm:odd}
 	Let $3\leq k\leq n-2$ be odd. Then
 	\[
 \Aut(\tilde{J}(n,k))=\Aut(C_n)\cong D_n,
 	\]
 	where $D_n$ denote the dihedral group of order $2n$.
 \end{theorem}
 
 \begin{proof}
 	Let $\pi\in \Aut(\tilde{J}(n,k))$. We first show that $\pi$ preserves
 	the adjacency relation in $C_n$. Let $a,b$ be adjacent
 	vertices of $C_n$. By Lemma~\ref{lem:interval}, either
 	\[
 	\pi(I(a,b))=I(\pi(a),\pi(b))
 	\]
 	or
 	\[
 	\pi(I(a,b))=X'\setminus I(\pi(a),\pi(b)).
 	\]
 	Since $a$ and $b$ are adjacent in $C_n$, either
 	$I(a,b)=\varnothing$ or $I(a,b)=X$. Thus, in either case,
 	\[
 	I(\pi(a),\pi(b))=\varnothing
 	\quad\text{or}\quad
 	I(\pi(a),\pi(b))=X'.
 	\]
 	Consequently, $\pi(a)$ and $\pi(b)$ are adjacent in $C_n$.
 	Hence $\pi\in\Aut(C_n)$.
 	
 	Conversely, let $\pi\in\Aut(C_n)$, and let
 	$A=C\cup\{a\}$ and $B=C\cup\{b\}$ be adjacent vertices of
 	$\tilde J(n,k)$, where $|C|=k-1$. Since $\pi$ is an
 	automorphism of $C_n$, it maps the two paths joining $a$
 	and $b$ onto the two paths joining $\pi(a)$ and $\pi(b)$.
 	Thus either
 	\[
 	\pi(I(a,b))=I(\pi(a),\pi(b))
 	\]
 	or
 	\[
 	\pi(I(a,b))=X'\setminus I(\pi(a),\pi(b)).
 	\]
 	
 	In the first case,
 	\[
 	|\pi(C)\cap I(\pi(a),\pi(b))|
 	=|C\cap I(a,b)|.
 	\]
 	In the second case,
 	\[
 	|\pi(C)\cap I(\pi(a),\pi(b))|
 	=|C\setminus I(a,b)|
 	=(k-1)-|C\cap I(a,b)|.
 	\]
 	Since $k-1$ is even, the two intersection cardinalities
 	have the same parity. Therefore, in either case,
 	\[
 	\epsilon(\pi(A),\pi(B))=\epsilon(A,B).
 	\]
 	Hence $\pi\in\Aut(\tilde{J}(n,k))$, and consequently
 	\[
 \Aut(\tilde{J}(n,k))=\Aut(C_n)\cong D_n.
 	\]
 \end{proof}

\subsection{Boundary cases: $k=1$ and $k=n-1$}

We first consider the boundary case $k=1$. Observe that $\tilde J(n,1)$ is the complete graph $K_n$
with all edges positive. In particular,
\[
\tilde J(n,1)=J(n,1),
\qquad
\Aut(\tilde J(n,1))=S_n.
\]
 
 For $k=n-1$, write the $(n-1)$-subsets of $[n]$ as
 \[
 A_i=[n]\setminus\{i\},\qquad i\in[n].
 \]
 Thus, the vertex set of $\tilde J(n,n-1)$ is identified with $[n]$, and its underlying graph is the complete graph $K_n$.
 
 For distinct $i,j\in[n]$, the edge-sign formula gives
 \[
 \epsilon(A_i,A_j)=(-1)^{|i-j|-1}.
 \]
 Hence, $A_iA_j$ is negative if $i$ and $j$ have the same parity, and positive otherwise.
 
 Define
 \[
 O=\{A_i:i\text{ is odd}\},
 \qquad
 E=\{A_i:i\text{ is even}\}.
 \]
 It follows that the negative-edge (red edge) subgraph of $\tilde J(5,4)$ consists of two
 disjoint complete graphs, $K_O$ and $K_E$, while the
 positive-edge (blue edge) subgraph is the complete bipartite graph
 $K_{O,E}$. This structure is illustrated in
 Figure~\ref{fig:boundary-n5} for $n=5$, where
 $O=\{A_1,A_3,A_5\}$ and $E=\{A_2,A_4\}$.

 \begin{figure}[ht]
 	\centering
 	\begin{tikzpicture}[
 		vertex/.style={
 			circle,
 			draw=black,
 			fill=white,
 			thick,
 			minimum size=9mm,
 			inner sep=1pt,
 			font=\small
 		},
 		negative/.style={red, very thick},
 		positive/.style={blue, thick}
 		]
 		
 		\node[vertex] (A1) at (0,2) {$A_1$};
 		\node[vertex] (A3) at (0,0) {$A_3$};
 		\node[vertex] (A5) at (0,-2) {$A_5$};
 		
 		\node[vertex] (A2) at (5,1) {$A_2$};
 		\node[vertex] (A4) at (5,-1) {$A_4$};
 		
 		\draw[negative] (A1) -- (A3);
 		\draw[negative] (A3) -- (A5);
 		\draw[negative] (A1) to[bend right=35] (A5);
 		
 		\draw[negative] (A2) -- (A4);
 		
 		\foreach \u in {A1,A3,A5} {
 			\foreach \v in {A2,A4} {
 				\draw[positive] (\u) -- (\v);
 			}
 		}
 			
 	\end{tikzpicture}
 	\caption{The twisted Johnson graph $\tilde J(5,4)$.}
 	\label{fig:boundary-n5}
 \end{figure}
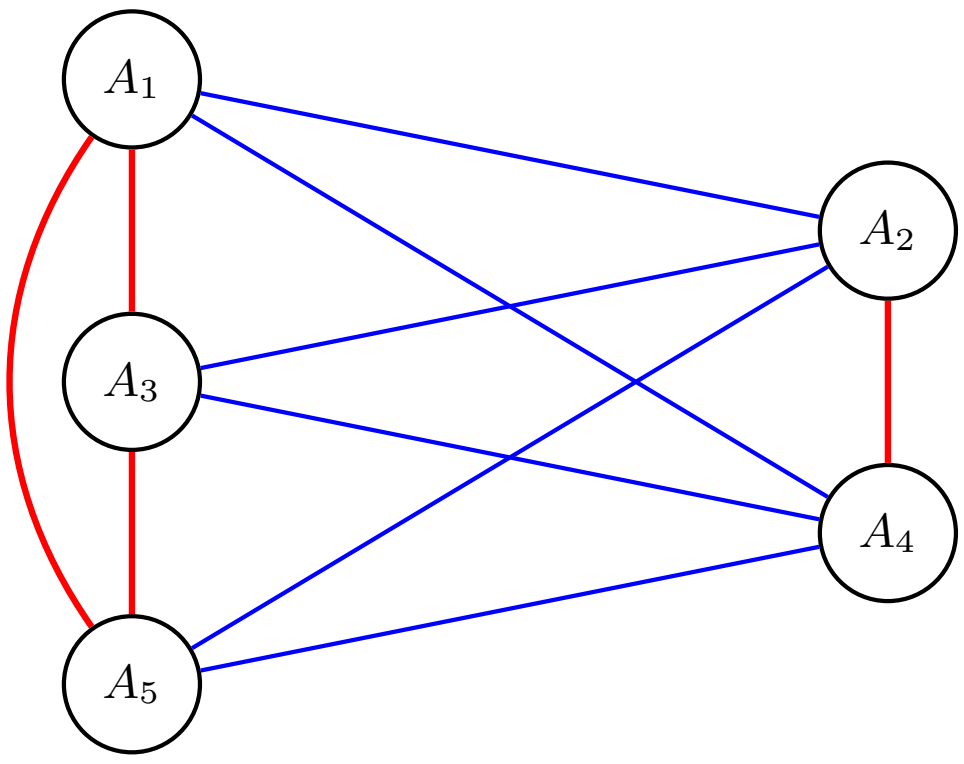
 \begin{remark}
 	The signed graph $\tilde J(n,n-1)$ is antibalanced,
 	since reversing all edge signs yields a balanced signed
 	graph with bipartition $(O,E)$; see~\cite[Proposition 2.1]{MR2899889}.
 \end{remark}
 
 \begin{lemma}
 	\label{lem:negative-aut}
 	Let $G^-$ denote the spanning subgraph of
 	$\widetilde J(n,n-1)$ consisting of its negative edges.
 	Then
 	\[
 	\Aut(\tilde J(n,n-1))
 	=
 	\Aut(G^-).
 	\]
 \end{lemma}
 
 \begin{proof}
 	Every automorphism of $\tilde J(n,n-1)$ preserves
 	edge signs and hence preserves the negative-edge subgraph
 	$G^-$. Thus,
 	\[
 	\Aut(\tilde J(n,n-1))
 	\subseteq \Aut(G^-).
 	\]
 	
 	Conversely, let $\psi\in\Aut(G^-)$. Then
 	$\psi$ preserves both edges and nonedges of $G^-$. Since
 	the underlying graph of $\tilde J(n,n-1)$ is complete,
 	the nonedges of $G^-$ are precisely the positive edges
 	of $\tilde J(n,n-1)$. Hence $\psi$ preserves both
 	negative and positive edges, and is therefore an
 	automorphism of $\tilde J(n,n-1)$.
 	
 	Consequently, the two automorphism groups coincide.
 \end{proof}
 
 \begin{theorem}
 	\label{thm:boundary}
 	For $n\geq 2$, the automorphism group of
 	$\tilde J(n,n-1)$ is given by
 	\[
 	\Aut(\tilde J(n,n-1))
 	\cong
 	\begin{cases}
 		S_{\frac{n+1}{2}}\times S_{\frac{n-1}{2}},
 		& n\text{ odd},\\[2mm]
 		(S_{\frac n2}\times S_{\frac n2})\rtimes\ZZ_2,
 		& n\text{ even}.
 	\end{cases}
 	\]
 \end{theorem}
 
 \begin{proof}
 	By Lemma~\ref{lem:negative-aut}, it suffices to determine
 	the automorphism group of $G^-=K_O\sqcup K_E$.
 	
 	If $n$ is odd, then $|O|=(n+1)/2$ and $|E|=(n-1)/2$.
 	Thus, the two components are nonisomorphic. By ~\cite[Theorem 14.6]{MR0256911}, the automorphism
 	group of their disjoint union is the direct product of
 	their automorphism groups. Hence
 	\[
 	\Aut(G^-)
 	\cong S_{\frac{n+1}{2}}\times S_{\frac{n-1}{2}}.
 	\]
 	
 	If $n$ is even, then $|O|=|E|=n/2$, so $G^-$ consists
 	of two isomorphic copies of $K_{n/2}$. By ~\cite[Theorem 14.5]{MR0256911},
 	\[
 	\Aut(G^-)
 	\cong
 	(S_{\frac n2}\times S_{\frac n2})\rtimes \ZZ_2.
 	\]
 	Here, the two factors of $S_{\frac n2}\times S_{\frac n2}$
 	permute the vertices within the two components independently,
 	while $\ZZ_2$ interchanges the components, thereby
 	swapping the two factors.
 \end{proof}

\section*{Acknowledgements}

I thank  Sridhar Narayanan and Shraddha Srivastava for discussions that provided the initial motivation for this work. I am grateful to Arvind Ayyer and Amritanshu Prasad for their encouragement and support. For computational experiments and conjecture formation, I made extensive use of SageMath ~\cite{sagemath}. ChatGPT (free version) was also used to assist with polishing some portion of the exposition.

\bibliographystyle{alpha}
\bibliography{master_refs}

\end{document}